\documentclass[conference]{IEEEtran}
\IEEEoverridecommandlockouts

\usepackage{cite}
\usepackage[margin=1in]{geometry}
\usepackage{amsmath,amssymb,amsthm}
\usepackage{graphicx}
\usepackage{xcolor}
\usepackage{booktabs}
\usepackage{algorithm}
\usepackage{algpseudocode}
\usepackage{microtype}
\usepackage[hidelinks]{hyperref}
\usepackage{verbatim}
\usepackage{caption}
\newcommand{\R}{\mathbb{R}}
\newcommand{\norm}[1]{\left\lVert #1 \right\rVert}
\newcommand{\abs}[1]{\left\lvert #1 \right\rvert}

\begin{document}

\title{Geometry-Aware Randomized Kaczmarz:\\
  Fairer Solutions on Non-Uniform Geometries
}

\author{\IEEEauthorblockN{ Alejandra Castillo}
\IEEEauthorblockA{\textit{Department of Mathematics} \\
\textit{Pomona College}\\
Claremont, CA, USA\\
alejandra.castillo@pomona.edu}
\and
\IEEEauthorblockN{ Jamie Haddock}
\IEEEauthorblockA{\textit{Department of Mathematics} \\
\textit{Harvey Mudd College}\\
Claremont, CA, USA\\
jhaddock@g.hmc.edu}
\and
\IEEEauthorblockN{ Iryna Hartsock}
\IEEEauthorblockA{\textit{Department of Machine Learning} \\
\textit{H. Lee Moffitt Cancer Center \& Research Institute}\\
Tampa, FL, USA\\
iryna.hartsock@moffitt.org}
\and
\IEEEauthorblockN{ Lara Kassab}
\IEEEauthorblockA{\textit{Department of Mathematics} \\
\textit{California State University Fullerton}\\
Fullerton, CA, USA\\
lkassab@fullerton.edu}
\and
\IEEEauthorblockN{ Deanna Needell}
\IEEEauthorblockA{\textit{Department of Mathematics} \\
\textit{University of California, Los Angeles}\\
Los Angeles, CA, USA\\
deanna@math.ucla.edu}
\and
\IEEEauthorblockN{ Alexander Sietsema}
\IEEEauthorblockA{\textit{Department of Mathematics} \\
\textit{University of California, Los Angeles}\\
Los Angeles, CA, USA\\
alexsietsema@math.ucla.edu}
}

\maketitle

\begin{abstract}
We propose \emph{Geometry-Aware Randomized Kaczmarz} (Geo-RK), a variant
of randomized Kaczmarz designed for inconsistent linear systems 
in which the rows of the coefficient matrix (i.e., observations) arise from a non-uniformly dense
sampling of an underlying geometric domain. 
Randomized Kaczmarz (RK) converges to within a bounded radius of the least squares solution, while Randomized Extended Kaczmarz (REK) converges to the least squares solution.
Since this solution is dominated by the
high-density regions of the geometry, it can lead to very large residuals in the sparser regions. 
Geo-RK estimates a local density 
for each row using a one-shot k-nearest-neighbor pass, then samples rows with probability proportional to a softmax in the current residual
scaled by this local density. 
A ``temperature" parameter allows one to interpolate between a ``density-equalized" RK and stochastic gradient descent on the residual infinity-norm 
(often referred to as a greedy step). We show experimentally that Geo-RK can improve fairness
across population groups with only a modest tradeoff in total error.
\end{abstract}


\section{Introduction and motivation}
The Kaczmarz method~\cite{karczmarz1937angenaherte} is an iterative algorithm used for solving overdetermined consistent linear systems. It has gained recent attention due to its efficiency and low memory footprint.  
Suppose $Ax = b$  where $A \in \R ^{m\times n}$ and $b \in \R^m$ ($m > n$) is a system of equations with unique solution $x_\star$.
The randomized Kaczmarz (RK)
variant~\cite{strohmer2009randomized} samples a
row $i$ with probability $\norm{a_i}^2/\norm{A}_F^2$ and projects the
current iterate onto the affine hyperplane $\{x:a_i^\top x=b_i\}$. We use $\| \cdot \|$ to denote the $\ell_2$ norm of a vector and $\| \cdot  \|_F$ the Frobenius norm of matrix.
For consistent systems, RK converges to the unique solution at a linear rate; for inconsistent systems it converges in expectation to the $\ell_2$ least-squares solution provided we use the column-projection correction (REK)~\cite{zouzias2013randomized} or tail
averaging~\cite{epperly2025randomized}.

A common scenario in scientific computing and machine learning is that the rows $a_i$ arise from observations on a geometrically non-uniform domain, often reflecting underrepresentation of some population subgroups.  
The least-squares solution weights each row equally regardless of where it sits in the
geometry, so the dense regions dominate the fit and leave the sparse
regions with disproportionately large residuals.  
In applications requiring fairness across subpopulations or accurate reconstruction across all spatial regions, minimizing average loss is insufficient and can be actively unfair;
this mirrors the well-documented phenomenon in machine learning whereby average-loss minimization amplifies representation disparity against  underrepresented groups~\cite{hashimoto2018fairness}.
We thus want a \emph{geometry-aware} Kaczmarz iterate whose residuals are
roughly balanced across the population.  We do not assume
the geometry is given: it must be learned online from $A$ and from
the residuals $r=Ax-b$ produced during the method itself.

We note that recent work has also explored fairness-motivated row  selection in the randomized Kaczmarz algorithm~\cite{fukuda2025sainteLague}, though in the context of massive MIMO precoding and with a notion of  fairness based on proportional apportionment. In contrast, Geo-RK defines  fairness as equitable residuals across geometrically underrepresented population subgroups, estimated directly from the data without requiring  group labels.


\section{Method}

Let $r(x)=Ax-b$ and $\rho_i$ be the local density of row $a_i$
in row space.  Geo-RK keeps the standard Kaczmarz row update but
uses a sampling distribution designed via two quantities:

\paragraph{Geometry (k-nearest-neighbor density)}
Compute, once at setup, the average distance $d_i$ from $a_i$ to its
$k$ nearest neighbors among the other rows of $A$, 
$$d_i=\frac{1}{k}\sum\limits_{j\in k\text{NN}(i)} \|a_i - a_j\|$$
and set
$\hat\rho_i = 1/(\varepsilon + d_i)$, a standard nonparametric local density estimate~\cite{biau2011weighted}, where $\varepsilon >0$ is a constant to prevent division by zero.
This costs $O(km\log m)$ and is dominated by the row updates.

\paragraph{Residual signal (softmax tilt)}
Maintain a residual snapshot $\bar r$, refreshed every $T$ iterations
as $\bar r \leftarrow Ax_k - b$.  Sample row $i$ with
\begin{equation}
  p_i \;\propto\; (1-\alpha)\,\frac{\exp \bigl(\beta\,\abs{\bar r_i}/\norm{\bar r}_\infty\bigr)}{\hat\rho_i}\,\norm{a_i}^2 \;+\; \alpha\,\frac{1}{m}
  \label{eq:sampling}
\end{equation}
where $\| \cdot \|_\infty$ denotes the $\ell^\infty$ norm.
When the temperature $\beta\to 0$, each region contributes equally regardless of
how many points it contains, while $\beta\to\infty$ means every step targets the worst-fit row.
The uniform mixture parameter $\alpha\in(0,1)$ guarantees every row
retains positive sampling mass to improve stability.

\begin{algorithm}[ht]
\caption{Geometry-Aware Randomized Kaczmarz (Geo-RK)}
\label{alg:georkaczmarz}
\renewcommand{\arraystretch}{1.5}
\begin{algorithmic}[1]
\Require $A\in\mathbb{R}^{m\times n},b\in\mathbb{R}^m$, iterations $K$, neighbors $k$, temperature $\beta$,  mixture $\alpha$, refresh period $T$, warmup $K_{\mathrm{w}}$
\State $d_i=\frac{1}{k}\sum _{j\in k\text{NN}(i)} \|a_i - a_j\|$ for all $i$
\State $\hat\rho_i \gets 1/(\varepsilon + d_i)$ for all $i$
\State $x \gets 0$;\; run $K_{\mathrm{w}}$ steps of standard RK to warm up
\For{$k=0,1,\dots,K-K_{\mathrm{w}}-1$}
  \If{$k \bmod T = 0$}
     \State $\bar r \gets Ax-b$;\; recompute $p$ via Eq.~\eqref{eq:sampling}
  \EndIf
  \State sample $i\sim p$;\; $x \gets x + (b_i - a_i^\top x)\,a_i/\norm{a_i}^2$
\EndFor
\State \Return tail-average of $x$ over the last half of the iterations
\end{algorithmic}
\end{algorithm}

As a side-effect of reducing the fairness gap, Geo-RK may also help to produce solutions with smaller $\ell^\infty$ residual norms. Minimizing the $\ell^\infty$ norm is useful in a variety of applications, including signal processing \cite{rateb2025efficient} and computer vision \cite{shen2014fast}.

\begin{figure}[t]
\centering
\includegraphics[width=0.96\linewidth]{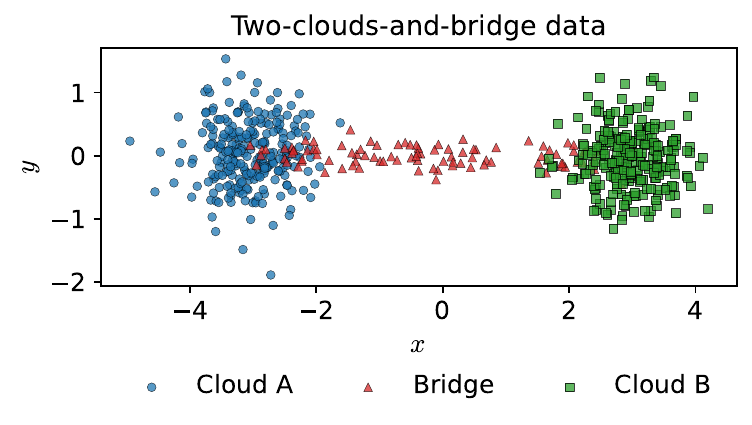}\\[0.05in]
\includegraphics[width=0.96\linewidth]{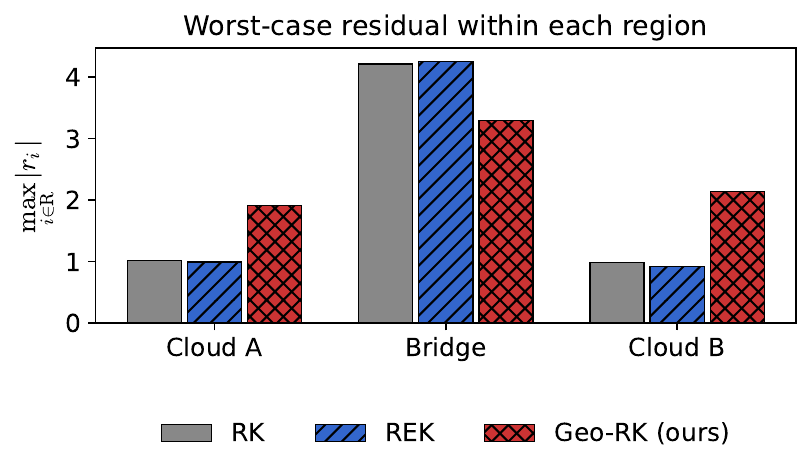}
\caption{Top: the $600$ data points, colored by region (and referred to as ``Cloud A" (left), ``Bridge" and ``Cloud B" (right)). Bottom:
worst-case per-row residual within each region for RK, REK, and
Geo-RK for a single run.
}
\label{fig:comparison-results}
\end{figure}

\begin{table*}[t]
\caption{Values reported as mean $\pm$ standard deviation across 50 random seeds. Metrics reflect competing objectives: lower $\norm{r}_2/\sqrt{m}$ indicates better least-squares fit, while lower $\norm{r}_\infty$  and lower fairness gap (defined in Eq. (2)) indicate better worst-case regional control and more balanced errors across sparse and dense regions. Geo-RK improves the fairness gap at a modest cost to least-squares fit.}
\begin{center}
\renewcommand{\arraystretch}{1.5}
\begin{tabular}{l rrrr}
\toprule
Metric & LSQ & RK & REK & \textbf{Geo-RK} \\
\midrule
$\norm{r}_2 / \sqrt{m}$ & $1.8629\pm0.0024$ & $1.8633\pm0.0023$ & $1.8629\pm0.0024$ & $2.1120\pm0.0216$ \\
$\norm{r}_\infty$ & $4.3018\pm0.0269$ & $4.3015\pm0.0367$ & $4.3018\pm0.0269$ & $\mathbf{3.3262\pm0.0627}$ \\
$\max_{\text{Cloud A}}\abs{r_i}$ & $0.9969\pm0.0608$ & $1.0052\pm0.0787$ & $0.9969\pm0.0608$ & $2.0264\pm0.1036$ \\
$\max_{\text{Bridge}}\abs{r_i}$ & $4.3018\pm0.0269$ & $4.3015\pm0.0367$ & $4.3018\pm0.0269$ & $\mathbf{3.3262\pm0.0627}$ \\
$\max_{\text{Cloud B}}\abs{r_i}$ & $1.0222\pm0.0606$ & $1.0326\pm0.0813$ & $1.0222\pm0.0606$ & $2.0477\pm0.0936$ \\
Fairness gap & $3.3286\pm0.0636$ & $3.3220\pm0.0874$ & $3.3286\pm0.0636$ & $\mathbf{1.3429\pm0.1246}$ \\
\bottomrule
\end{tabular}
\label{tab:comparison-results}
\end{center}
\end{table*}

\begin{figure*}
\centering
\includegraphics[width=0.96\linewidth]{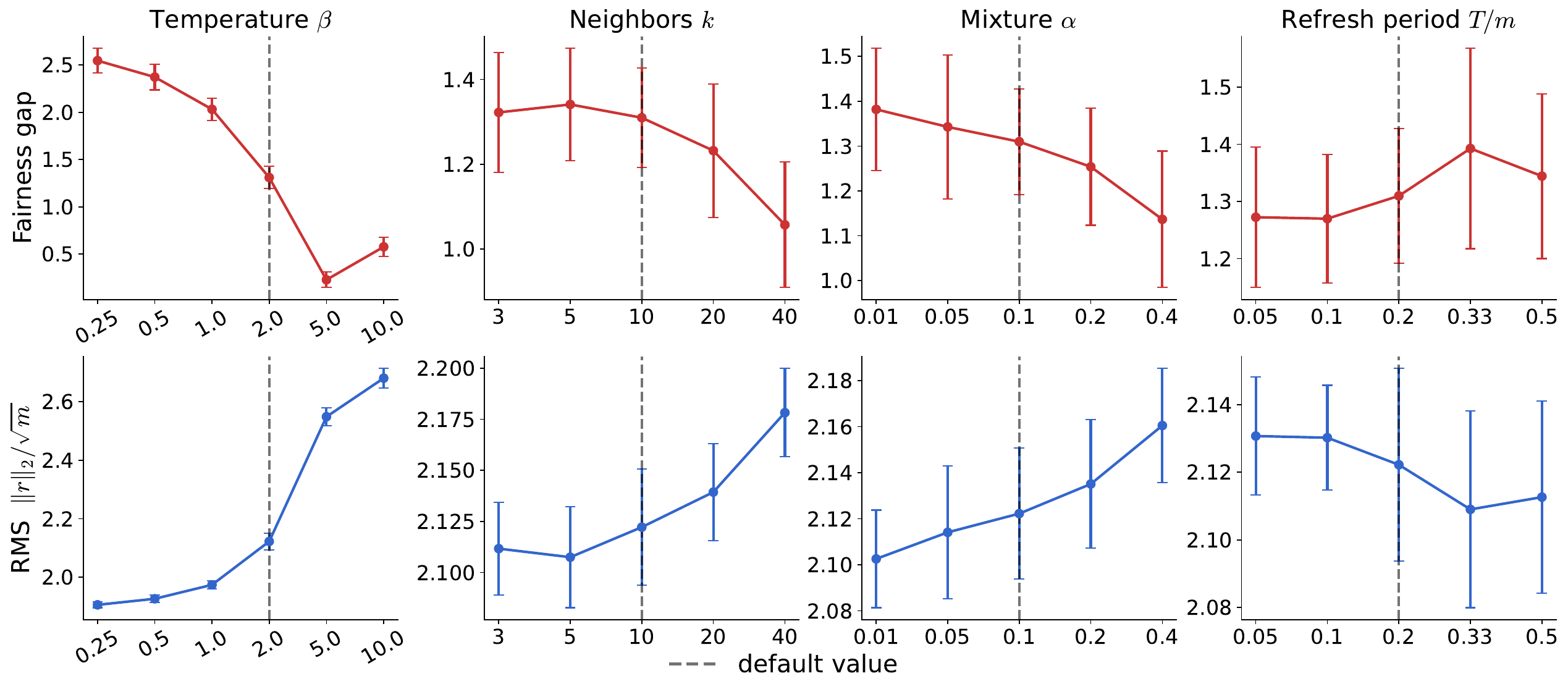}
\caption{Sensitivity of Geo-RK to each hyperparameter swept independently while holding the remaining three fixed at their defaults $k=10$, $\beta=2$, $\alpha=0.1$, $T=m/5$. Each point reports the mean $\pm$ standard deviation over 20 random seeds. The dashed vertical line marks the default value used in Fig.~\ref{fig:comparison-results} and Table~\ref{tab:comparison-results}.
}
\label{fig:geo-rk-sensitivity}
\end{figure*}


\section{Experiments}

We demonstrate the efficacy of our method on real and synthetic data.

\subsection{Synthetic data}
\label{subsec:synthetic}

As an initial demonstration of the method, we compare the three methods RK, REK, and Geo-RK on a synthetic dataset consisting of two ``clouds" (dense regions) and a ``bridge" (sparse region) between them, as illustrated in the top plot of Fig.~\ref{fig:comparison-results}.

Let $\max_{i \in R} |r_i|$ denote the maximum residual in region $R$.
We define the \textit{fairness gap} as the range of worst-case residuals 
across regions (i.e., the difference between the highest and lowest per-region 
maximum residual) which captures imbalance without assuming which region 
is disadvantaged. Mathematically,
\begin{equation}
    \max_{R \in \mathcal{R}} \max_{i \in R} |r_i| - \min_{R \in \mathcal{R}} \max_{i \in R} |r_i|
\end{equation}
where $\mathcal{R} = \{\text{Cloud A, Bridge, Cloud B}\}$.

\paragraph{Setup}
We sample $m=600$ points in $\R^2$: two Gaussian clouds at
$(\pm 3,0)$ with $250$ points each (std 0.5) and a sparse
``bridge'' of $100$ points sampled by linearly interpolating between the two cluster centers with small additive Gaussian noise (std 0.15). 
We augment each data point to $(1,x,y)$, so
$A\in\R^{600\times 3}$ and define $b \in \R^{600}$ with $$b_i = \begin{cases} 0.5x + \eta_i & \text{if } i \in \text{bridge} \\ 0.5x + 5 + \eta_i & \text{otherwise } i \in {\text{clouds}} \end{cases}$$ where $\eta_i\sim\mathcal{N}(0,0.05^2)$.  


\paragraph{Comparison Results}
Each experiment is repeated over 50 independent seeds. Within each seed, a single dataset is generated and all three methods are initialized from the same random state, ensuring their sampling trajectories are directly comparable. Each method runs for 50 epochs ($K=50m$ row updates), and the returned solution is a tail average over the final $50\%$ of iterations to reduce limit-cycle variance on the inconsistent system.

For Geo-RK, we set $k=10$, $\beta=2$, $\alpha=0.1$, $T=m/5$ which we elaborate more on in the next subsection.
Fig.~\ref{fig:comparison-results} reports the worst-case residual within each
region; Table~\ref{tab:comparison-results} gives the global summary.  
RK and REK reproduce LSQ behavior throughout (see Table~\ref{tab:comparison-results}). Geo-RK reduces the fairness gap from $3.33 \pm  0.06$ for LSQ to $1.34 \pm 0.12$ at a modest RMS cost ($1.86 \to 2.11$), confirming the expected fairness-efficiency tradeoff.

\paragraph{Sensitivity Analysis}
To assess the sensitivity of Geo-RK to its hyperparameters, we independently sweep each of the four parameters while holding the remaining three fixed at their default values  above.
Each configuration is evaluated over 20 independent seeds. Within each seed, data generation and solver randomness are controlled by separate random streams, ensuring that all hyperparameter values within a seed are evaluated on an identical dataset while maintaining independent solver trajectories. Performance is reported as mean $\pm$ standard deviation of the RMS residual and fairness gap across seeds.

As shown in Fig.~\ref{fig:geo-rk-sensitivity}, $\beta$ has by far the strongest influence: the fairness gap decreases sharply from approximately 2.5 at $\beta = 0.25$ to a minimum near $\beta = 5$ while RMS increases monotonically, confirming the fairness-efficiency tradeoff identified in Table~\ref{tab:comparison-results}. 
The neighborhood size $k$ and mixture weight $\alpha$ exhibit moderate, consistent trends -- larger values modestly improve fairness at a small cost to RMS.
The refresh period $T/m$ has negligible effect across all values tested.

\subsection{Communities and Crime Dataset}
\label{subsec:communities}

We evaluate these methods on the Communities and Crime Dataset \cite{communities_and_crime_183}, which is widely-used in fairness applications \cite{le2022survey}. The dataset contains crime and socio-economic records for a number of communities, including demographic, housing, and violent crime information. We use a normalized version of the dataset, which normalizes each column to $[0,1]$ after thresholding outliers.

We use this dataset to predict violent crime per population based on the available socio-economic information. In pre-processing, we remove columns and rows with predominantly missing values, leaving a dataset of 1993 communities with 100 features. To identify protected groups, we label each community with its maximum normalized racial group, which roughly corresponds to the group with the largest percent of its maximum relative to all communities. This pre-processing is consistent with prior work applying linear models to this dataset \cite{do2022fair}. The resulting dataset contains 88 communities labeled Asian, 218 labeled Black, 115 labeled Hispanic, and 1572 labeled White.

\begin{figure}
    \centering
    \includegraphics[width=0.7\linewidth]{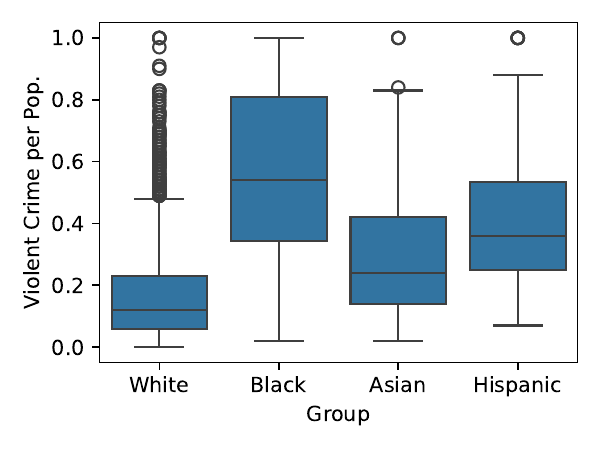}
    \caption{Distribution of violent crime per population (target) for each protected group for the Communities and Crime Dataset.}
    \label{fig:labels}
\end{figure}

In Figure~\ref{fig:labels}, we plot a summary of the distribution of the target variable for each population, stratified by protected group. We observe that despite the White group having a much smaller median crime rate, it contains a number of outlier populations with very high crime rates, which raises the observed worst-case maximum residuals minimized by our method.

\begin{figure}
    \centering    \includegraphics[width=1.0\linewidth]{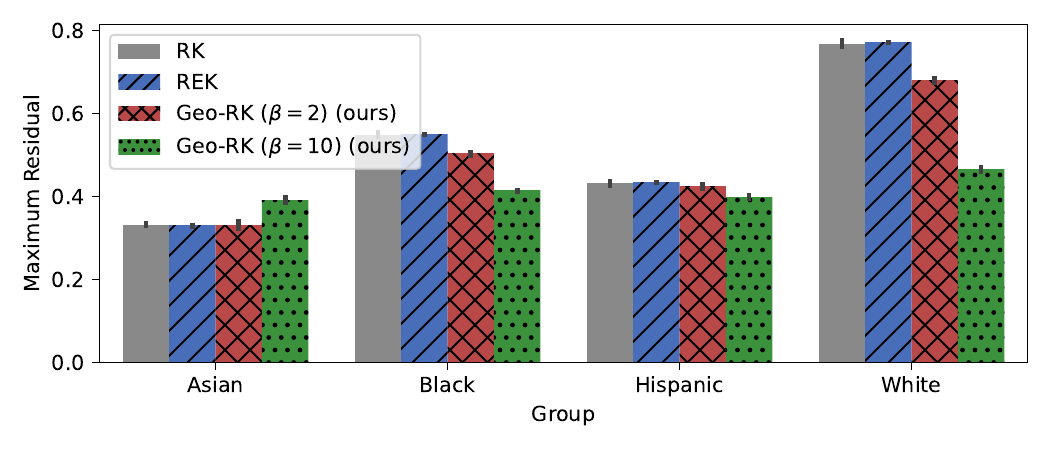}
    \caption{Worse-case maximum residual for each method across protected groups for the Communities and Crime Dataset. Each method is averaged across 10 trials, with error bars shown at the top of each bar. Geo-RK is run with hyperparameters $k=10, \alpha=0.1$, and $T=m/5$, with two choices of $\beta$.}
    \label{fig:communities}
\end{figure}

To fit a linear model on this data, we follow the process of Section~\ref{subsec:synthetic}, using $\beta=100$ instead of $\beta=10$. For Geo-RK, we compare the default temperature setting $\beta=2$ with a much higher weighting $\beta=100$. Each experiment is repeated for 10 independent random seeds. In Figure~\ref{fig:communities}, we plot the average worst-case maximum residual in each group for each methods. We observe that Geo-RK with $\beta=10$ has a significantly smaller fairness gap compared to the other three methods, and minimizes the worst-case residual for the Black, Hispanic, and White groups with only a slightly higher worst-case residual for the Asian group. The other methods, including Geo-RK with $\beta=2$, exhibit a much larger fairness gap, and tend to have much higher worst-case residuals for the White group, likely due to the effects observed in Figure~\ref{fig:labels}.

\subsection{Law School (LSAC) dataset}

We run a similar experiment on the LSAC Law School Dataset \cite{wightman1998lsac}, which is also commonly used in fairness applications \cite{le2022survey}. The dataset contains record of law school student results. We preprocess the data as in \cite{do2022fair} to include the variables corresponding to sex, White or Non-White race attribute (following common practice for this dataset as in \cite{le2022survey}), LSAT scores, and undergraduate GPAs. The target variable is the student's final law school GPA, standardized to Z-scores.

\begin{figure*}
    \centering    \includegraphics[width=1.0\linewidth]{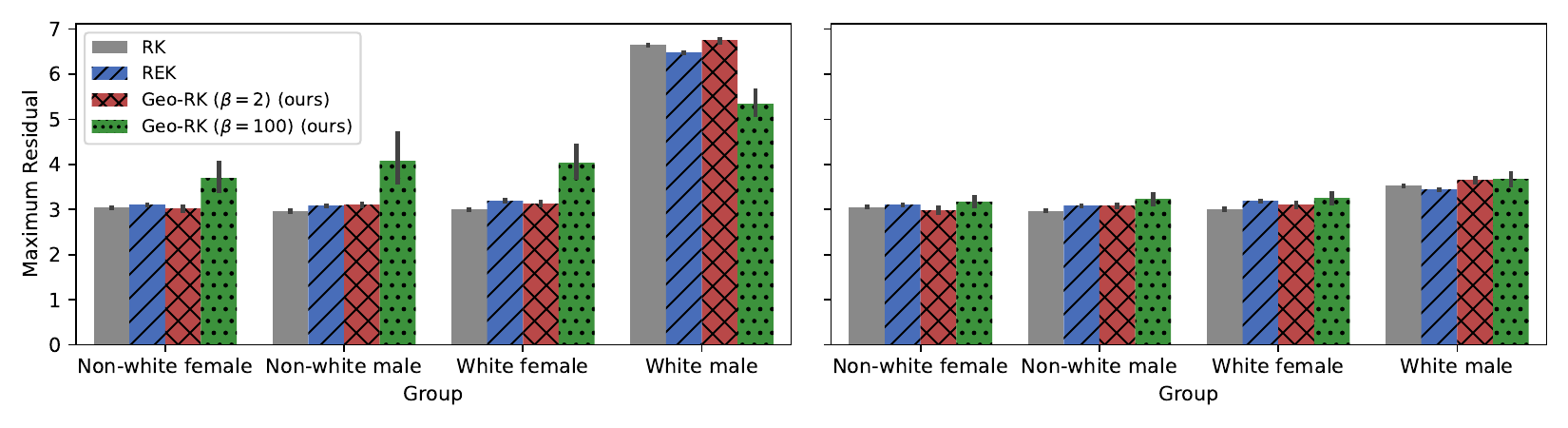}
    \caption{Worse-case maximum residual for each method across protected groups for the LSAC Dataset with outlier row (left) and without outlier row (right). Each method is averaged across 10 trials, with error bars shown at the top of each bar. Geo-RK is run with hyperparameters $k=10, \alpha=0.1$, and $T=m/5$, with two choices of $\beta$.}
    \label{fig:lsac}
\end{figure*}

In this experiment, we explicitly consider the role of outliers in the learned fairness gap. The LSAC dataset contains one significant outlier: an individual recorded as a white male with a very high undergraduate GPA and LSAT score, but extremely low law school GPA. We fit the linear models in the same manner as Section~\ref{subsec:communities}, fitting separately with and without the outlier individual. In Figure~\ref{fig:lsac}, we show the results of this process: when including the outlier row (left), Geo-RK improves the fairness gap significantly, at the cost of larger residuals on the non-outlier groups; with the outlier removed, the performance gap is much smaller. This demonstrates that while Geo-RK can be effective at mitigating the fairness gap, additional care may be necessary in preprocessing data to ensure that outliers do not disproportionately skew observed fairness results. We also note that outlier mitigation is a well-known concern with $l^\infty$ methods \cite{sim2006removing}.

\section{Discussion}

Geo-RK is a modification of Randomized Kaczmarz that exploits
geometry estimated from the data and residuals to deliver a fairer
solution on non-uniformly dense domains.  The temperature parameter
$\beta$ provides a continuous knob between a density-equalized
$\ell_2$ solution ($\beta\to 0$) and a $\ell_\infty$
solution ($\beta\to\infty$). In experiments, we demonstrate that Geo-RK produces smaller maximum residual gaps across groups on synthetic data as well as real societal data. Natural extensions include (i) replacing the kNN density with either a more computationally efficient estimator or a graph-Laplacian density that adapts to intrinsic manifold geometry, (ii) adapting $\beta$ along an
annealing schedule, and (iii) deriving convergence rates.

\section*{AI Disclosure Statement}
The generative AI tool Claude (Anthropic) was used to assist with code writing and manuscript polishing. All AI-assisted content was reviewed and verified by the authors, who take full responsibility for the content of this paper.

\section*{Acknowledgment}
The authors are grateful to AIM for supporting the SQuaRE program that catalyzed this work. DN and AS were partially supported by NSF DMS 2408912, 2522495 and 2136090. JH was partially supported by NSF CAREER 2440040.

\bibliographystyle{ieeetr}  
\bibliography{bib}

\end{document}